\documentclass[11pt,a4paper]{article}
\usepackage[T1]{fontenc}
\usepackage{lmodern}
\usepackage{amsmath,amssymb,amsthm,mathtools}
\usepackage[margin=28mm,top=26mm,bottom=27mm,headheight=14pt,headsep=8mm]{geometry}
\usepackage{microtype,fancyhdr,xcolor}
\definecolor{linkblue}{RGB}{34,64,96}
\usepackage[colorlinks=true,linkcolor=linkblue,citecolor=linkblue,urlcolor=linkblue,
  bookmarksnumbered=true,pdfauthor={Roberto Longo},
  pdftitle={Half-sided modular inclusions revisited},
  pdfsubject={Half-sided modular inclusions and translation-dilation relations}]{hyperref}

\newcommand{\HH}{\mathcal H}
\newcommand{\R}{\mathbb R}
\newcommand{\C}{\mathbb C}
\newcommand{\Dom}{\operatorname{Dom}}
\newcommand{\Fix}{\operatorname{Fix}}
\newcommand{\Ran}{\operatorname{Ran}}
\newcommand{\one}{\mathbf 1}
\newcommand{\sa}{\mathrm{sa}}
\newtheorem{theorem}{Theorem}
\newtheorem{lemma}[theorem]{Lemma}
\newtheorem{corollary}[theorem]{Corollary}
\numberwithin{equation}{section}
\title{\LARGE\bfseries Half-sided modular inclusions revisited
}
\author{Roberto Longo\\[3pt]
\small Department of Mathematics, University of Rome Tor Vergata\\
\small Via della Ricerca Scientifica, 1, 00133 Rome, Italy}
\date{8 December 2026}

\begin{document}
\maketitle

\begin{abstract}
For a half-sided inclusion \(K\subset H\) of standard subspaces,
we prove directly the essential self-adjointness of \(\log\Delta_K-\log\Delta_H\)
on the intersection of the two operator domains. The real Lax--Phillips
theorem applies to the action of the unitary modular group on \(H\).
We identify its outgoing part with copies of a scalar inclusion in
which the two modular Hamiltonians are unitarily conjugate first-order
differential operators. 
This gives a new proof of the standard subspace version of the Wiesbrock-Araki-Zsid\'o theorem, 
hence of its original von Neumann algebraic version.
An appendix proves the real translation
representation theorem used in the argument.
\end{abstract}

\section{Introduction}

Modular theory associates a canonical dynamics with a standard real
subspace of a complex Hilbert space. A closed real subspace \(H\subset\HH\)
is standard if \(H\cap iH=\{0\}\) and \(H+iH\) is dense in \(\HH\).
Its Tomita operator \(S_H(h+ik)=h-ik\) has polar decomposition
\(S_H=J_H\Delta_H^{1/2}\), and the modular unitaries
\(\Delta_H^{it}\) preserve \(H\). This setting includes the modular
data of a von Neumann algebra \(M\) with a cyclic and separating
vector \(\Omega\): the associated standard subspace is
\(\overline{M_{\sa}\Omega}\). It also isolates the Hilbert space
structure underlying the one-particle description of local quantum
fields; see \cite{Longo}.

For an inclusion \(K\subset H\) of standard subspaces, the extra
condition
\[
        \Delta_H^{-it}K\subset K\qquad(t\geq0)
\]
is called a half-sided modular inclusion, with the sign convention
used throughout this note. Although only the modular dynamics of
\(H\) is prescribed, this one-sided invariance forces a second
symmetry: a strongly continuous unitary translation group
\(U(a)=e^{iaP}\), with \(P\geq0\), such that
\[
 U(a)H\subset H\quad(a\geq0),\qquad U(1)H=K,\qquad
 \Delta_H^{it}U(a)\Delta_H^{-it}=U(e^{-2\pi t}a).
\]
Thus the modular group acts as dilations of the translation parameter.
The canonical normalization of the generator is
\[
        P=\overline{\frac{\log\Delta_K-\log\Delta_H}{2\pi}},
\]
where the difference is initially defined on the intersection of the
two operator domains.

Historically, Borchers~\cite{Borchers} proved in 1992 that a positive-energy
unitary one-parameter group implementing endomorphisms of a von Neumann algebra for positive parameters,
and fixing a cyclic and separating vector,
obeys dilation commutation relations with the modular group. Wiesbrock's 1993 theorem reversed this perspective:
a half-sided modular inclusion of von Neumann algebras with a common
cyclic and separating vector determines such a translation group
\cite{Wiesbrock}. His paper proof contained a gap concerning
the essential selfadjointness of the difference of the modular Hamiltonians. 
Araki and Zsid\'o supplied a complete, different proof based on 
a clever holomorphic function analysis  \cite{AZ}. 
The standard-subspace
version is developed in \cite{Longo}, which gives real Hilbert space
versions of the Borchers and Wiesbrock theorems following the
Araki--Zsid\'o approach. These results explain how
translation--dilation symmetry can be recovered from the relative
position of modular objects.

Ref. \cite{LW} described standard-pair endomorphisms through
symmetric inner functions. Ref. \cite{LR} established the
corresponding dilation-side description for half-sided modular
inclusions. We use their analytic criterion for preserving a standard
subspace in Section~\ref{sec:scalar}; after constructing translations,
we discuss uniqueness and these endomorphism semigroups in
Section~\ref{sec:commutation}.

The purpose of this note is to prove the standard-subspace theorem
through a real Lax--Phillips translation representation. The main
operator-theoretic point is that the difference of the two modular
Hamiltonians is densely defined, positive and essentially
self-adjoint on its natural domain. The proof separates a common
summand, on which the translation generator vanishes, from an outgoing
summand modeled by \(P=M_{e^\theta}\) and the dilation generator
\(-i\,d/d\theta\). Section~\ref{sec:commutation} then derives the
translation--dilation relations directly from this simultaneous model,
including the domain statement needed for their infinitesimal form.

For a derivation of Borchers' theorem from the real Lax--Phillips
theorem, see Adamo, Neeb and Schober~\cite[Section~2.4]{ANS}.
For the strip-reflection proof, see Florig~\cite{Florig} and its
standard-subspace adaptation in \cite[Theorem~2.2.1]{Longo}.

The translation--dilation relations also give a quadratic-form
version of the modular difference. Corollary~\ref{thm:forms} shows
that finite absolute first modular moments at two distinct cuts are
equivalent to a finite absolute first modular moment at one cut
together with finite translation energy. On this joint domain the
difference of the two modular logarithm forms is the translation
energy multiplied by \(2\pi\) times the separation of the cuts; for
increasing cuts its closure is defined on all of \(\Dom P^{1/2}\).

The motivation for this note comes from a book in praparation in collaboration with 
R. Correa da Silva and G. Lechner; see \cite{book} for the first chapter. 

\section{The difference on its natural domain}\label{sec:mainstatement}

Let \(K\subset H\) be standard real subspaces of a complex Hilbert space
\(\HH\). For any such subspace \(M\) write \(A_M=-\log\Delta_M\) for its
modular Hamiltonian. We use the convention
\begin{equation}\label{eq:hsm}
  V_s=\Delta_H^{-is/(2\pi)}=e^{isA_H/(2\pi)},\qquad
  V_sK\subset K\quad(s\geq0).
\end{equation}

\begin{theorem}\label{thm:main}
Under \eqref{eq:hsm}, the operator
\begin{equation}\label{eq:P0}
 P_0=\frac{A_H-A_K}{2\pi}
     =\frac{\log\Delta_K-\log\Delta_H}{2\pi},
 \qquad \Dom P_0=\Dom A_H\cap\Dom A_K ,
\end{equation}
is densely defined, positive and essentially self-adjoint.
Set \(F=\bigcap_{s\in\R}V_sK\) and \(\HH_F=\overline{F+iF}\).
For a real Hilbert space \(E\) with complexification \(E_{\C}\), there
is a unitary identification under which
\begin{equation}\label{eq:normal}
  \HH=\HH_F\oplus L^2(\R,d\theta;E_{\C}),\qquad
  \overline{P_0}=0_{\HH_F}\oplus M_{e^\theta}.
\end{equation}
Here \(M_{e^\theta}\) has its maximal multiplication domain.
\end{theorem}

This is the generator assertion of Wiesbrock's theorem
\cite{Wiesbrock,AZ}. Our starting group is \(V_s\), which is already
given by the modular operator of \(H\). Lax--Phillips theory describes
its action on the nested real subspaces \(V_sK\). The positive
translation group of the inclusion is obtained at the end by
exponentiating \(\overline{P_0}\).

\section{Lifting the real modular representation}

A closed real subspace \(M\subset\HH\) is standard when \(M+iM\) is
dense and \(M\cap iM=\{0\}\). The closed antilinear involution
\[
 S_M(h+ik)=h-ik\quad(h,k\in M),\qquad
 S_M=J_M\Delta_M^{1/2},
\]
defines its modular data. Polar decomposition and \(S_M^{-1}=S_M\)
give \(J_M^2=\one\) and \(J_M\Delta_M J_M=\Delta_M^{-1}\). Thus the
unitaries \(\Delta_M^{it}\) commute with \(S_M\) and preserve
\(M=\Fix S_M\). If a complex unitary \(U\) carries \(M_1\) onto
\(M_2\), the equality \(US_{M_1}U^*=S_{M_2}\) on their full domains
gives \(U\Delta_{M_1}U^*=\Delta_{M_2}\).

Write \(\alpha_M(h,k)=\operatorname{Re}\langle h,k\rangle\) and
\(\beta_M(h,k)=\operatorname{Im}\langle h,k\rangle\), taking the scalar
product linear in its first variable. The polariser \(d_M\) is
determined by \(\beta_M(h,k)=\alpha_M(h,d_Mk)\).
We use \cite[Proposition~2.4, eq.~(16)]{Weyl}:
\begin{equation}\label{eq:polariser}
       d_M=i\tanh\!\left(\tfrac12\log\Delta_M\right)\big|_M.
\end{equation}
Although the proposition assumes factoriality, its proof of this
bounded identity, eqs.~(18)--(19), uses only standardness.
Thus it applies here without factoriality; no inverse polariser is used.

Give \(M\) the real scalar product \(\alpha_M\).
Its Hilbert space complexification \(M_{\C}\) has norm
\(\|h+i_{\mathrm f}k\|^2=\|h\|^2+\|k\|^2\), with formal imaginary
unit \(i_{\mathrm f}\). The complex-linear map
\(j_M(h+i_{\mathrm f}k)=h+ik\) is bounded and injective, with range
\(\Dom S_M=M+iM\). Define the self-adjoint operator \(T_M\) by
\[
       \big(\Delta_M^{it}|_M\big)_{\C}=e^{itT_M}.
\]
The bounded intertwiner \(j_M\) and functional calculus give
\[
 j_M\,i_{\mathrm f}\tanh(T_M/2)
      =i\tanh\!\left(\tfrac12\log\Delta_M\right)j_M
      =j_M(d_M)_{\C}.
\]
Here the last equality follows from \eqref{eq:polariser} on the real
and imaginary summands. Injectivity of \(j_M\) yields
\begin{equation}\label{eq:realpolariser}
       (d_M)_{\C}=i_{\mathrm f}\tanh(T_M/2).
\end{equation}
Thus the real modular representation determines the polariser.

\begin{lemma}[Lifting an orthogonal intertwiner]\label{lem:lift}
Let \(M_j\subset\HH_j\) be standard, and let \(q:M_1\to M_2\) be an
orthogonal isomorphism intertwining their modular groups on the real
spaces. Then \(q\) extends uniquely to a complex unitary
\(\widetilde q:\HH_1\to\HH_2\) intertwining the modular groups.
A real orthogonal projection commuting with the modular group lifts
to a complex orthogonal projection.
\end{lemma}

\begin{proof}
The complexification \(q_{\C}\) intertwines \(e^{itT_{M_1}}\) and
\(e^{itT_{M_2}}\). Equation~\eqref{eq:realpolariser} gives
\(qd_{M_1}=d_{M_2}q\). Therefore
\[
 \beta_{M_2}(qh,qk)
 =\alpha_{M_2}(qh,d_{M_2}qk)
 =\alpha_{M_1}(h,d_{M_1}k)
 =\beta_{M_1}(h,k).
\]
Since \(q\) also preserves the real scalar product, it preserves the
full complex scalar product on real vectors. Standardness makes
\[
        h+ik\longmapsto qh+iqk,\qquad h,k\in M_1,
\]
well defined. Expanding scalar products shows that this map is
isometric on \(M_1+iM_1\), with range \(M_2+iM_2\).
Density gives the unique unitary extension; the intertwining relation
extends by continuity.

For a real orthogonal projection \(p\) commuting with the modular
group, apply the first assertion to the orthogonal involution
\(r=2p-\one\) of \(M\). Its extension \(\widetilde r\) is a unitary
involution, so \((\one+\widetilde r)/2\) is a complex orthogonal
projection extending \(p\).
\end{proof}

For the spectral multiplicity argument below, we also record a
canonical unitary from \(M_{\C}\) onto \(\HH\).
For \(v=h+i_{\mathrm f}k\), the parallelogram identity gives
\[
 \|j_Mv\|^2+\|S_Mj_Mv\|^2
       =\|h+ik\|^2+\|h-ik\|^2=2\|v\|^2.
\]
Consequently
\begin{equation}\label{eq:Q}
 Q_M=2^{-1/2}(1+\Delta_M)^{1/2}j_M:M_{\C}\longrightarrow\HH
\end{equation}
is an isometry. It is onto because
\(\Ran j_M=\Dom\Delta_M^{1/2}\) and
\((1+\Delta_M)^{1/2}\) maps that domain onto \(\HH\).
Both \(j_M\) and \(Q_M\) intertwine the complexified real modular
group with the ambient modular group.

If \(Y\subset M\) is a closed real subspace invariant under every
\(\Delta_M^{it}\), its real orthogonal projection \(p_Y\) commutes
with the group. The range of its lift is precisely
\(\overline{Y+iY}\), since \(M+iM\) is dense and the lift sends this
dense subspace onto \(Y+iY\).

\section{The outgoing part of the inclusion}\label{sec:outgoing}

View \(V\) in \eqref{eq:hsm} as an orthogonal group on the real Hilbert
space \(H\). The subspaces \(V_sK\) decrease as \(s\) increases.
The closure \(Y=\overline{\bigcup_{s\in\R}V_sK}\) of their union is a real
subspace of \(H\) invariant under all \(V_s\). By Lemma~\ref{lem:lift},
the projection onto \(Y\) lifts to a complex projection fixing \(K\).
It fixes the dense subspace \(K+iK\), so it is the identity. Thus
\begin{equation}\label{eq:total}
       \overline{\bigcup_{s\in\R}V_sK}=H
       \qquad\text{in the real Hilbert space }H .
\end{equation}

The intersection \(F=\bigcap_sV_sK\) is also invariant under \(V\).
Let \(p_F\) be its real orthogonal projection and \(e_F\) its lift.
Since \(F\subset K\), \(p_FK=F=p_FH\). Both \(e_F\) and \(1-e_F\)
preserve \(H\) and \(K\). For \(M=H,K\) they therefore decompose the
domain \(M+iM\) and commute there with \(S_M\), by its defining formula.
It follows by taking polar decompositions on the two summands that
they reduce both modular operators. In particular
\begin{equation}\label{eq:splitting}
 \begin{aligned}
     \HH&=\HH_F\oplus\HH_1,\qquad &&\HH_1=(1-e_F)\HH,\\
     H&=F\oplus H_1, &&H_1=H\ominus_{\R}F,\\
     K&=F\oplus K_1, &&K_1=K\ominus_{\R}F .
 \end{aligned}
\end{equation}
Each real subspace here is standard in its indicated complex summand.
Indeed, totality follows by projecting \(M+iM\), and separation
follows from \(M\cap iM=0\). On \(\HH_F\) the two modular Hamiltonians
are the same operator \(A_F\).

An \emph{outgoing triple} \((X,D,R)\) consists of a real Hilbert space
\(X\), a closed real subspace \(D\subset X\), and a strongly continuous
one-parameter orthogonal group \(R=(R_s)_{s\in\R}\) on \(X\) satisfying
\[
 R_sD\subset D\ (s\geq0),\qquad
 \bigcap_{s\in\R}R_sD=\{0\},\qquad
 \overline{\bigcup_{s\in\R}R_sD}=X .
\]
Thus the translates decrease as \(s\) increases, have no nonzero
common vector, and their union is dense in \(X\).

\begin{theorem}[Real Lax--Phillips translation representation]\label{thm:LP}
Let  \((X,D,R)\) be an outgoing triple. 
%Let \(D\) be a closed subspace of a real Hilbert space \(X\) carrying a
%strongly continuous orthogonal group \(R_s\). Suppose
%\[
% R_sD\subset D\ (s\geq0),\qquad
% \bigcap_{s\in\R}R_sD=0,\qquad
% \overline{\bigcup_{s\in\R}R_sD}=X .
%\]
Then for some real Hilbert space \(E\) there is an orthogonal
equivalence of triples
\begin{equation}\label{eq:LP}
 (X,D,R_s)\ \simeq\
 \big(L^2(\R;E),L^2(\R_+;E),\tau_s\big),
 \qquad (\tau_s g)(x)=g(x-s).
\end{equation}
Here \(L^2(\R_+;E)\) is embedded by extension by zero.
\end{theorem}

These are the outgoing subspace conditions of Lax and Phillips
\cite[Ch.~II]{LP}. The real version is stated in
\cite[Thm.~1.1.4]{Schober} and proved in Appendix~\ref{app:LP}.
For \((H_1,K_1,V_s|_{H_1})\), the intersection is \(F\cap H_1=0\),
and application of \(1-p_F\) to \eqref{eq:total} gives the dense union.
Thus this triple is outgoing. To recover the modular operator of \(K_1\), we
realize the same outgoing triple inside an explicit complex standard
inclusion.

\section{A scalar model for the outgoing triple}\label{sec:scalar}

On \(\HH_*=L^2(\R,d\theta)\) put
\[
  B=-i\frac{d}{d\theta},\quad \Dom B=H^1(\R),\qquad
  (D_sf)(\theta)=f(\theta+s)=\big(e^{isB}f\big)(\theta).
\]
Let \(C\) denote pointwise complex conjugation and set
\[
  \delta=e^{-2\pi B},\qquad
  H_*=\Fix(Ce^{-\pi B}).
\]
Since \(CBC=-B\), \(Ce^{-\pi B}\) is a closed antilinear involution
on the dense domain \(\Dom e^{-\pi B}\). For such an involution \(S\),
every \(v\in\Dom S\) decomposes as
\((v+Sv)/2+i(v-Sv)/(2i)\) into a fixed vector plus \(i\) times a fixed
vector, and the two real summands have zero intersection. Hence \(H_*\)
is standard, \(S_{H_*}=Ce^{-\pi B}\) and
\begin{equation}\label{eq:scalarMod}
       \Delta_{H_*}=\delta,\qquad \Delta_{H_*}^{-is/(2\pi)}=D_s .
\end{equation}

For \(a\in\R\) let \(m_a\) denote multiplication by
\(e^{ia e^\theta}\), and put \(K_*=m_1H_*\). We prove
\begin{equation}\label{eq:inner}
          m_aH_*\subset H_*\quad(a\geq0)
\end{equation}
using the analytic criterion of \cite[Lemma~2.1]{LW}, also stated
in \cite[Proposition~4.1]{LR}. For a standard subspace \(M\), a bounded
complex-linear operator \(R\) preserves \(M\) precisely when
\(t\mapsto\Delta_M^{-it}R\Delta_M^{it}\) extends to a bounded,
weakly continuous function on \(0\leq\operatorname{Im}z\leq1/2\),
analytic in the interior, with value \(J_MRJ_M\) at \(z=i/2\).

Here the real modular orbit of \(m_a\) has the continuation
\[
 F_a(z)f(\theta)=\exp\!\left(ia e^{2\pi z+\theta}\right)f(\theta),
 \qquad F_a(t)=\delta^{-it}m_a\delta^{it}.
\]
For \(a\geq0\) and \(0\leq\operatorname{Im}z\leq1/2\),
\[
 \left|\exp\!\left(ia e^{2\pi z+\theta}\right)\right|
 =\exp\!\left[-a e^{2\pi\operatorname{Re}z+\theta}
                    \sin(2\pi\operatorname{Im}z)\right]\leq1.
\]
Dominated convergence gives strong continuity on the closed strip;
the bounded analytic multipliers give weak analyticity inside.
Moreover \(F_a(i/2)=m_{-a}=Cm_aC\). Since \(J_{H_*}=C\), the criterion
proves \eqref{eq:inner}. This argument uses only the explicit modular
data of \(H_*\), so no reconstruction theorem is assumed.

We record the strip realization needed to prove that the scalar
triple is outgoing. It is the standard-pair model described in
\cite[Section~2, before Theorem~2.3]{LW}.
Use the Fourier convention
\(\widehat f(p)=(2\pi)^{-1/2}\int e^{-ip\theta}f(\theta)\,d\theta\).
For \(f\in\Dom e^{-\pi B}\) write \(f_y=e^{-yB}f\) for
\(0\leq y\leq\pi\). Its Fourier transform is \(e^{-yp}\widehat f(p)\).
Fourier inversion yields a holomorphic function
\(f(\theta+iy)=f_y(\theta)\) for \(0<y<\pi\). Indeed, on the two
half-axes Cauchy--Schwarz bounds the integral by the \(L^2\)-norms of
\(\widehat f\) and \(e^{-\pi p}\widehat f\) times decaying exponentials
in \(L^2\). The boundary limits are strong in \(L^2\) by dominated
convergence. For \(f\in H_*\) the boundary condition and the spectral
interpolation estimate are
\begin{equation}\label{eq:Hardy}
 f_\pi=Cf,\qquad
 \|f_y\|_2\leq\|f\|_2^{1-y/\pi}\|f_\pi\|_2^{y/\pi}=\|f\|_2 .
\end{equation}

The product \(\exp(ia e^z)f(z)\), for \(a\geq0\), is analytic in
the strip and uniformly bounded in \(L^2\), with lower boundary
\(m_af\). Since \(m_af\in H_*\) by \eqref{eq:inner}, uniqueness of
\(L^2\) Hardy-strip boundary values identifies it with the strip
continuation of \(m_af\). Thus
\begin{equation}\label{eq:boundarymult}
        (m_af)_y(\theta)=\exp(ia e^{\theta+iy})f_y(\theta)
        \qquad(f\in H_*,\ 0\leq y\leq\pi).
\end{equation}
In particular \(K_*\) is a standard subspace contained in \(H_*\).
The change of variable \(\theta\mapsto\theta+s\) gives
\(D_s m_a D_{-s}=m_{e^s a}\), hence \(D_s K_*=m_{e^s}H_*\).

\
\section{Identification of the multiplicity}

\begin{lemma}\label{lem:modelLP}
The real triple \((H_*,K_*,D_s|_{H_*})\) is outgoing and has
Lax--Phillips multiplicity one.
\end{lemma}

\begin{proof}
The spaces \(m_aH_*\), \(a>0\), decrease as \(a\) increases, by
\eqref{eq:inner}. Their union is dense in \(H_*\) since \(m_a\to\one\)
strongly as \(a\downarrow0\). To check their intersection, take
\(f\in\bigcap_{a>0}m_aH_*\). For every \(a>0\),
\(g_a=m_{-a}f\) belongs to \(H_*\) and \(\|g_a\|_2=\|f\|_2\).
Apply \eqref{eq:boundarymult} to \(f=m_ag_a\) on the middle line
of the strip. Since \(m_a(\theta+i\pi/2)=e^{-a e^\theta}\), we have
\begin{equation}\label{eq:purity}
 \big\|e^{a e^\theta} f_{\pi/2}(\theta)\big\|_2
       =\|(g_a)_{\pi/2}\|_2\leq\|f\|_2 .
\end{equation}
Letting \(a\) tend to infinity through the positive integers gives
\(f_{\pi/2}=0\) by monotone convergence. The operator
\(e^{-\pi B/2}\) is injective, so \(f=0\). Since \(a=e^s\) runs through
all positive values, the outgoing conditions hold.

Let \(E_*\) be the real multiplicity space supplied by
Theorem~\ref{thm:LP}. Complexifying its translation representation
gives the regular shifts on \(L^2(\R;(E_*)_{\C})\).
On the other hand \(Q_{H_*}\) in \eqref{eq:Q} identifies this same
complexified group with \(D_s\) on the scalar space \(L^2(\R,d\theta)\).
Fourier transformation turns \(D_s\) into multiplication by \(e^{isp}\).
It has simple Lebesgue spectrum, so its commutant is the abelian
algebra of scalar multiplication operators. The commutant of the
shifts with fibre \((E_*)_{\C}\) contains all constant operators on
that fibre. Thus \(\dim_{\C}(E_*)_{\C}\leq1\), and the scalar model is
nonzero. This gives \(\dim_{\R}E_*=1\).
\end{proof}

Let \(E\) be the real multiplicity space of \((H_1,K_1,V)\) from
Section~\ref{sec:outgoing}. Form the orthogonal sum of scalar models
indexed by an orthonormal basis of \(E\). Its complex Hilbert space is
\(\HH_E=L^2(\R,d\theta;E_{\C})\). Denote its real subspaces by \(H_E\)
and \(K_E=m_1H_E\). Equivalently, \(H_E\) is the closure of the finite
real sums \(f(\theta)e\) with \(f\in H_*\), \(e\in E\). The Tomita
operators and their polar decompositions are the direct sums of the
scalar ones. In particular \(\Delta_{H_E}^{-is/(2\pi)}=D_s\) on
\(\HH_E\), where \(D_s\) acts componentwise.

By Lemma~\ref{lem:modelLP}, the outgoing translation representation
of \(H_E,K_E,D_s\) has real fibre \(E\). In fact the orthogonal sum
of the scalar real shift spaces is \(L^2(\R;E)\), and the sum of
their outgoing subspaces is \(L^2(\R_+;E)\). Composing the two
equivalences with \eqref{eq:LP} gives an orthogonal map
\[
        q:H_1\longrightarrow H_E,\qquad
        qK_1=K_E,\qquad qV_s=D_s q\quad\text{on }H_1 .
\]
Lemma~\ref{lem:lift} extends \(q\) to a complex unitary
\(\HH_1\to\HH_E\) carrying both subspaces onto their counterparts.
In particular it conjugates \emph{both} modular Hamiltonians, including
their operator domains. In the resulting decomposition the modular groups
are explicitly
\[
  \Delta_H^{-is/(2\pi)}\simeq V_s^F\oplus D_s,\qquad
  \Delta_K^{-is/(2\pi)}\simeq V_s^F\oplus m_1D_s m_1^* ,
\]
where \(V_s^F=\Delta_F^{-is/(2\pi)}\) on \(\HH_F\).

\section{The common domain and an explicit core}

On \(\HH_E\) let \(B=-i\,d/d\theta\) with domain
\(H^1(\R;E_{\C})\), the space of \(L^2\) functions whose distributional
derivative is in \(L^2\). Let \(M=M_{e^\theta}\) with
\(\Dom M=\{f\in\HH_E:e^\theta f\in\HH_E\}\), and write \(m=m_1\).
From \eqref{eq:scalarMod} and \(K_E=mH_E\) we obtain the
equalities of self-adjoint operators
\begin{equation}\label{eq:twoH}
   A_{H_E}=2\pi B,\qquad
   A_{K_E}=2\pi mBm^*,\qquad \Dom A_{K_E}=mH^1(\R;E_{\C}).
\end{equation}
For \(f\in H^1(\R;E_{\C})\) the local distributional product rule gives
\[
         (m^* f)'=m^*(f'-i e^\theta f).
\]
As \(m\) is unitary and \(f'\in L^2\), this derivative belongs to
\(L^2\) exactly when \(e^\theta f\in L^2\). Hence
\begin{equation}\label{eq:domain}
 \begin{aligned}
 \Dom A_{H_E}\cap\Dom A_{K_E}&=H^1(\R;E_{\C})\cap\Dom M,\\
 (A_{H_E}-A_{K_E})f/(2\pi)&=Bf-mBm^*f=Mf
       \quad\text{on this domain}.
 \end{aligned}
\end{equation}

The maximal multiplication operator \(M\) is positive and self-adjoint.
Its graph norm is the \(L^2\) norm for the measure
\((1+e^{2\theta})\,d\theta\). The space
\begin{equation}\label{eq:core}
     \mathcal C=C_c^\infty(\R)\odot E_{\C}
\end{equation}
of finite sums of smooth compactly supported scalar functions times
constant vectors is dense in this graph norm. Indeed, first truncate
to a compact interval. On a slightly larger compact interval the
weight is bounded above and below by positive constants, so approximation
there by finite-rank simple functions and then by smooth compactly
supported functions gives the assertion. It follows from
\(\mathcal C\subset H^1\cap\Dom M\) and \eqref{eq:domain} that the
closure of the difference on its natural domain is exactly \(M\).

\begin{proof}[Conclusion of the proof of Theorem~\ref{thm:main}]
In the decomposition \eqref{eq:splitting}, the coincident summand
contributes the zero operator on \(\Dom A_F\), whose closure is zero
on all of \(\HH_F\). The unitary of the preceding section identifies
the other summand with \eqref{eq:domain}. Consequently
\[
 \Dom P_0 \simeq \Dom A_F\oplus(H^1\cap\Dom M),\qquad
 \Dom\overline{P_0}\simeq\HH_F\oplus\Dom M .
\]
Under this identification \(\Dom A_F\oplus\mathcal C\) is a core
contained in \(\Dom P_0\). This proves \eqref{eq:normal}, positivity
and essential self-adjointness.
\end{proof}

\section{Translation--dilation commutation relations}\label{sec:commutation}

Put \(P=\overline{P_0}\) and \(U(a)=e^{iaP}\), \(a\in\R\).
Theorem~\ref{thm:main} and the simultaneous identification of the
modular groups give
\begin{equation}\label{eq:affinemodel}
 U(a)=\one_{\HH_F}\oplus m_a,\qquad
 V_s=V_s^F\oplus D_s,\qquad
 (m_af)(\theta)=e^{ia e^\theta}f(\theta).
\end{equation}
In particular \(U\) is strongly continuous and has positive generator.
Equation~\eqref{eq:inner}, applied componentwise, gives
\begin{equation}\label{eq:translationinclusion}
         U(a)H\subset H\quad(a\geq0),\qquad U(1)H=K.
\end{equation}
The common summand \(\HH_F\) contributes the identity to \(U\);
its modular dynamics \(V_s^F\) need not be trivial.

\subsection*{The unitary relations}
For \(f\in\HH_E\), a direct computation gives
\[
 (D_sm_aD_{-s}f)(\theta)
       =e^{ia e^{\theta+s}}f(\theta)
       =(m_{e^s a}f)(\theta).
\]
Together with \eqref{eq:affinemodel}, this proves the global identity
\begin{equation}\label{eq:affine}
       V_sU(a)V_{-s}=U(e^s a)\qquad(s,a\in\R).
\end{equation}
Since \(V_s=\Delta_H^{-is/(2\pi)}\), the usual modular parametrization
is obtained by setting \(s=-2\pi t\):
\begin{equation}\label{eq:borchers}
 \boxed{\ \Delta_H^{it}U(a)\Delta_H^{-it}
                 =U(e^{-2\pi t}a)\ }\qquad(t,a\in\R).
\end{equation}
These are the translation--dilation commutation relations. More
explicitly, define \(T(a,s)=U(a)V_s\). Then
\[
 T(a,s)T(b,r)=T(a+e^s b,s+r),
\]
which is the group law for the orientation-preserving affine maps
\(x\mapsto e^s x+a\). Thus \(T\) is a strongly continuous unitary
representation of the translation--dilation group with nonnegative
translation generator.

The second modular group satisfies the same covariance. Indeed,
unitary covariance of modular data and \(K=U(1)H\) give
\begin{equation}\label{eq:innermodular}
 W_s:=\Delta_K^{-is/(2\pi)}
       =U(1)V_sU(-1)=U(1-e^s)V_s.
\end{equation}
Consequently
\[
 W_sU(a)W_{-s}=U(e^s a),\qquad
 \Delta_K^{it}U(a)\Delta_K^{-it}=U(e^{-2\pi t}a).
\]
Geometrically, \(V_s\) and \(W_s\) implement dilations about \(0\)
and \(1\), respectively. Their relative motion is a translation:
\begin{equation}\label{eq:relativeflow}
 V_sW_{-s}=U(e^s-1),\qquad
 \Delta_H^{it}\Delta_K^{-it}=U(e^{-2\pi t}-1).
\end{equation}
This also recovers \(U\) directly from the two modular groups: the
parameters \(e^s-1\) range over \((-1,\infty)\), and the remaining
translations are obtained by taking inverses.

\subsection*{Uniqueness and endomorphism semigroups}
The structural conclusion agrees with \cite[Proposition~4.2]{LR}.
For completeness, its uniqueness argument applies here as follows.
Let \(U_1,U_2\) be two positive-generator groups satisfying
\(U_j(a)H\subset H\) for \(a\geq0\) and \(U_j(1)H=K\).
Borchers' theorem \cite[Theorem~2.27]{ANS} gives
\(V_sU_j(a)V_{-s}=U_j(e^sa)\).
Set \(R(a)=U_2(-a)U_1(a)\). Since \(R(1)H=H\), modular covariance
implies that \(R(1)\) commutes with \(V_s\). Consequently
\[
        R(e^s)=V_sR(1)V_{-s}=R(1).
\]
Strong continuity as \(s\to-\infty\) gives \(R(1)=\one\);
hence \(U_1(a)=U_2(a)\) for \(a>0\), and then for all \(a\).

On the outgoing summand, the scalar model is the irreducible
standard pair of \cite{LW}; its copies account for the real
multiplicity \(E\). In the scalar case, the translation-commuting
unitaries preserving \(H_*\) are
\(\varphi(P_*)\), \(P_*=M_{e^\theta}\), where \(\varphi\) is symmetric
inner on the upper half-plane \cite[Corollary~2.4]{LW}.
Here symmetric inner means bounded analytic with unimodular
boundary values and
\(\varphi(-p)=\overline{\varphi(p)}\) almost everywhere.
The multipliers \(m_a\), \(a\geq0\), correspond to
\(\varphi_a(p)=e^{iap}\).

There is also a dilation-side counterpart on the nondegenerate outgoing
summand. For such a pair, write \(D_H=A_H/(2\pi)\) and set
\[
 \mathcal E_H(K)=
 \{R\text{ unitary}:RH=H,\ RK\subset K\}.
\]
For an irreducible standard pair,
\cite[Theorem~4.5]{LR} identifies this semigroup with
\[
        \mathcal E_H(K)=
        \{\varphi(D_H):\varphi\text{ symmetric inner on the upper half-plane}\}.
\]
For reducible nondegenerate pairs, that theorem still gives the inclusion from
right to left. Thus functions of the translation generator preserving
the outer subspace have a counterpart in functions of the dilation
generator preserving the inner subspace. These classifications
describe the structure obtained here; they are not used to assume
the existence or essential self-adjointness of \(P\).

\subsection*{Generators and domains}
Stone's theorem applied to \eqref{eq:affine} gives an equality of
self-adjoint operators, including their domains:
\begin{equation}\label{eq:generatorcovariance}
 V_s\Dom P=\Dom P,\qquad V_sPV_{-s}=e^sP.
\end{equation}
In modular time this is
\(\Delta_H^{it}P\Delta_H^{-it}=e^{-2\pi t}P\).
The infinitesimal relation requires a common domain for the products.
In the simultaneous model, set
\[
 \mathcal D_\infty(A_F)=\bigcap_{n\geq1}\Dom A_F^n,\qquad
 \mathcal D=\mathcal D_\infty(A_F)\oplus
             \big(C_c^\infty(\R)\odot E_{\C}\big).
\]
Transport \(\mathcal D\) back to \(\HH\) by the unitary identification.
Spectral cutoffs for \(A_F\), and smooth compactly supported
approximation on the outgoing summand, show that \(\mathcal D\)
is a common core for \(A_H,A_K,P\). For \(A_K\), one can also use
that multiplication by \(m_1\) maps
\(C_c^\infty(\R)\odot E_{\C}\) onto itself. This domain is invariant
under the three generators and under \(V_s,W_s,U(a)\).

On its outgoing part, \(A_H=2\pi B\), \(P=M_{e^\theta}\), and
\[
 [B,M_{e^\theta}]f
 =-i\frac{d}{d\theta}(e^\theta f)
       +i e^\theta f'=-i e^\theta f.
\]
On the common summand \(P=0\). Hence, on \(\mathcal D\),
\begin{equation}\label{eq:lie}
 \boxed{\ [A_H,P]=-2\pi iP,\qquad [A_K,P]=-2\pi iP\ }.
\end{equation}
The second equality follows also from
\(A_K=A_H-2\pi P\) on this domain. Equivalently, for the normalized
dilation generator \(D=A_H/(2\pi)\), one has \([D,P]=-iP\), or
\([\log\Delta_H,P]=2\pi iP\). The signs follow from the convention
\eqref{eq:hsm}.

Essential self-adjointness makes the translation generator canonical;
the simultaneous Lax--Phillips model supplies its covariance with
the modular dynamics. Thus the unitary relations above follow from
an explicit action on the whole Hilbert space, and the commutators
are their infinitesimal form on the specified invariant core.

\section{Fractional domains and the closed form difference}
\label{sec:fractional}
Put \(P=\overline{P_0}\), \(H_a=U(a)H\), and \(L_a=\log\Delta_{H_a}\)
for \(a\in\R\); thus \(L_a=-A_{H_a}\) in the Hamiltonian convention of
Section~\ref{sec:mainstatement}. For a self-adjoint operator \(T\), write \(q_T\) for the signed
spectral first moment on \(\Dom |T|^{1/2}\).

\begin{corollary}\label{thm:forms}
If \(a\ne b\) and \(0<s<1\), the three pairwise intersections of
\(\Dom |L_a|^s\), \(\Dom |L_b|^s\), and \(\Dom P^s\) coincide.
On this common domain at \(s=1/2\),
\begin{equation}\label{eq:formdifference}
 q_{L_b}(\xi)-q_{L_a}(\xi)
      =2\pi(b-a)\|P^{1/2}\xi\|^2 .
\end{equation}
For \(b>a\), the difference is a closable nonnegative form. Its closure
is the right-hand side of \eqref{eq:formdifference} on \(\Dom P^{1/2}\).
\end{corollary}

\begin{proof}
Modular covariance gives \(L_a=U(a)L_0U(-a)\). The dilation relation in Section~\ref{sec:commutation},
with \(V_s=e^{-isL_0/(2\pi)}\), gives
\begin{equation}\label{eq:cutproduct}
 e^{-itL_a}e^{itL_b}=U\big((b-a)(e^{2\pi t}-1)\big).
\end{equation}
For any self-adjoint \(T\), the spectral theorem and Tonelli's theorem
give
\[
 \int_{\R}\|(e^{itT}-1)\xi\|^2\,\frac{dt}{|t|^{1+2s}}
 =c_s\||T|^s\xi\|^2,\qquad
 c_s=\int_{\R}|e^{it}-1|^2\,\frac{dt}{|t|^{1+2s}}\in(0,\infty),
\]
with the right side interpreted as \(+\infty\) off the domain.
Apply the triangle inequality in this weighted \(L^2\) space to the
three pairwise distances between \(\xi,e^{itL_a}\xi,e^{itL_b}\xi\).
By \eqref{eq:cutproduct}, the distance between the last two vectors is
\(\|(U(r(t))-1)\xi\|\), where \(r(t)=(b-a)(e^{2\pi t}-1)\).
Away from \(t=0\) the integrals of the bounded increments are finite.
Near zero the change of variable \(t\mapsto r(t)\) preserves
integrability against the corresponding power weight: \(r'(0)\ne0\).
Thus the three distances are square integrable exactly under the
respective three domain conditions, and any two imply the third.

For \(\xi\in\Dom |T|^{1/2}\), the increment has norm
\(o(|t|^{1/2})\), by dominated convergence using
\(|e^{itx}-1|^2/|t|\leq C|x|\). Also the derivative of
\(\langle\xi,e^{itT}\xi\rangle\) at zero is \(i q_T(\xi)\), with inner
products linear in the second variable. Expand
\(\langle e^{itL_a}\xi,e^{itL_b}\xi\rangle\) at zero. The product of
the two increments is \(o(|t|)\), so the derivative is
\(i(q_{L_b}(\xi)-q_{L_a}(\xi))\). By \eqref{eq:cutproduct} it is also
\(i r'(0)\|P^{1/2}\xi\|^2\), proving \eqref{eq:formdifference}.
Polarization gives the corresponding sesquilinear identity.

Finally, \(\Dom A_F\oplus\mathcal C\), with \(\mathcal C\) as in
\eqref{eq:core}, lies in the common domain and is a core for \(P^{1/2}\):
on the outgoing part the graph norm is the \(L^2\) norm for
\((1+e^\theta)d\theta\), and the same truncation and approximation
used for \(P\) applies. On the coincident part \(P=0\) and
\(\Dom A_F\) is dense. This proves the claimed closure.
\end{proof}

In particular, finite absolute first modular moment at one cut and
finite translation energy imply finite absolute first modular moment
at every cut. With infinite translation energy, it can be finite at
at most one cut. The latter possibility occurs in the scalar model of
Section~\ref{sec:scalar}: take the bottom boundary of the strip function
\[
 f(z)=\big((z-i\pi/2)^2+R^2\big)^{-1},\qquad R>\pi/2 .
\]
It has uniformly bounded horizontal \(L^2\) norms and satisfies
\(f(\theta+i\pi)=\overline{f(\theta)}\), hence its bottom boundary
belongs to \(H_*\) by the strip characterization. This boundary is in
\(H^1(\R)\), but \(e^{\theta/2}f(\theta)\notin L^2(\R)\). It has
finite absolute first modular moment exactly at the reference cut.

\section{The original Wiesbrock-Araki-Zsid\'o theorem}
Let \({\cal N}\subset {\cal M}\subset B(\HH)\) have a common cyclic and separating
unit vector \(\Omega\), with \(\Delta_{\cal M}^{-it}{\cal N}\Delta_{\cal M}^{it}\subset {\cal N}\)
for \(t\geq0\). For \({\cal X}={\cal M},{\cal N}\), let
\(H({\cal X})=\overline{{\cal X}_{\sa}\Omega}\). This is the fixed real subspace
of the Tomita operator \(S_{\cal X}\). Indeed \(S_{\cal X}\) fixes \({\cal X}_{\sa}\Omega\).
Conversely, approximating a fixed vector \(\xi\) in the Tomita graph
by \(x_n\Omega\) gives \(x_n\Omega,x_n^*\Omega\to\xi\), and hence
\((x_n+x_n^*)\Omega/2\to\xi\). Thus \(H({\cal X})\) is standard and its
modular operator is \(\Delta_{\cal X}\). Since the modular group fixes
\(\Omega\), \(K=H({\cal N})\subset H=H({\cal M})\) satisfies \eqref{eq:hsm}.
Theorem~\ref{thm:main} gives essential self-adjointness of
\[
 P : = \frac{\log\Delta_{\cal N}-\log\Delta_{\cal M}}{2\pi}
 \quad\text{on }\Dom\log\Delta_{\cal N}\cap\Dom\log\Delta_{\cal M} .
\]
As a consequence we have
\[
 U(a){\cal M}U(-a)\subset {\cal M}\quad(a\geq0),\qquad U(1){\cal M}U(-1) = {\cal N},\qquad
 \Delta_{\cal M}^{it}U(a)\Delta_{\cal M}^{-it}=U(e^{-2\pi t}a),
\]
with $U$ the unitary one-parameter group generated by $P$. 

\section*{Acknowledgments}
This manuscript was partly written with the assistance of ChatGPT. 

\appendix
\section{Proof of the real Lax--Phillips theorem}\label{app:LP}

Let \(G\) be the skew-adjoint generator of the real orthogonal group
in Theorem~\ref{thm:LP}. Its Cayley transform
\[
      W=(G+1)(G-1)^{-1}=\one-2(1-G)^{-1},
      \qquad (1-G)^{-1}x=\int_0^\infty e^{-s}R_sx\,ds
\]
is orthogonal, and \(WD\subset D\). The Cayley map is one-to-one
on the imaginary axis and \(W\) has no fixed vectors, since
\((1-G)^{-1}\) is injective. By the spectral calculus \(R_s=e^{sG}\)
is a bounded Borel function of \(W\) after complexification. Therefore
any closed real subspace reducing \(W\) also reduces \(R_s\).

The subspace \(D_\infty=\bigcap_{n\geq0}W^nD\) reduces \(W\), since
\(WD_\infty=D_\infty\). It lies in \(D\) and is invariant under every
\(R_s\), hence lies in \(\bigcap_s R_sD=0\).
Likewise \(\overline{\bigcup_{n\geq0}W^{-n}D}\) reduces \(W\) and
contains \(D\), so it contains every \(R_sD\) and is all of \(X\).
With \(E=D\ominus WD\), the orthogonal identity \(D=E\oplus WD\)
now gives
\begin{equation}\label{eq:wold}
    D=\bigoplus_{n\geq0}W^nE,\qquad
    X=\bigoplus_{n\in\mathbb Z}W^nE .
\end{equation}
For the first equality the remainder spaces \(W^nD\) decrease to zero.
The second follows by translating the first and taking the dense union.

Take right shifts \(\tau_sg(x)=g(x-s)\) on
\(X_0=L^2(\R;E)\) and \(D_0=L^2(\R_+;E)\).
These satisfy the outgoing conditions by their supports. Write \(G_0\)
and \(W_0\) for their generator and Cayley transform. On \(D_0\)
the restricted resolvent \(T=(1-G_0)^{-1}|_{D_0}\) and its adjoint are
\[
 (Tf)(x)=\int_0^x e^{y-x}f(y)\,dy,\qquad
 (T^*g)(y)=\int_y^\infty e^{y-x}g(x)\,dx .
\]
Thus \(g\in D_0\ominus W_0D_0\) exactly when \(g=2T^*g\).
The locally absolutely continuous function \(h=T^*g\) has \(h'=h-g\),
so \(g=2h\) forces \(h'=-h\). Conversely \(g(y)=e^{-y}k\), \(k\in E\),
satisfies the equation. It follows that \(k\mapsto\sqrt2\,e^{-y}k\) on
\(\R_+\), extended by zero, is an isometry of \(E\) onto
\(D_0\ominus W_0D_0\).

Extend this isometry by matching all its bilateral \(W\)- and
\(W_0\)-translates in \eqref{eq:wold}. The resulting orthogonal map
from \(X\) onto \(X_0\) carries \(D\) onto \(D_0\) and intertwines the
Cayley transforms. Recovering \(R_s\) and \(\tau_s\) by the same
spectral calculus shows that it intertwines them as well. This proves
Theorem~\ref{thm:LP}.

\end{document}